\documentclass{article}
\usepackage[T1]{fontenc}
\usepackage[sc,osf]{mathpazo}
\usepackage{amsmath}
\usepackage{amssymb}
\usepackage{latexsym}
\usepackage{amsthm}
\usepackage{mathrsfs} 
\usepackage{wasysym}
\usepackage{fancyhdr}
\usepackage{amsfonts}
\usepackage{amssymb}
\usepackage{epsfig}
\usepackage{epstopdf}
\usepackage[normalem]{ulem}
\usepackage{eucal}
\usepackage{tikz}
\usepackage{hyperref}
\usepackage{algorithm}
\usepackage{algpseudocode}
\usepackage{subcaption}

\usetikzlibrary{shapes.geometric}
\tikzstyle{uStyle}=[shape = circle, minimum size = 5pt, inner sep = 2.2pt,
outer sep = 0pt, fill=black, semithick, draw]
\tikzstyle{lStyle}=[shape = circle, minimum size = 5pt, inner sep = 0.5pt, 
outer sep = 0pt, font=\footnotesize]
\tikzstyle{vlStyle}=[shape = circle, minimum size = 4pt, inner sep = 1.0pt, 
outer sep = 0pt, draw, fill=white, semithick, font=\footnotesize]

\newtheorem{Theorem}{Theorem}[section]
\newtheorem{Corollary}[Theorem]{Corollary}

\newtheorem{prop}[Theorem]{Proposition}
\newtheorem{Conjecture}[Theorem]{Conjecture}

\newtheorem{Lemma}[Theorem]{Lemma}

\title{Minimum degree and $2$-connected subgraphs}
\author{
Lin Tian\thanks{Department of Mathematical Sciences and Center for Computational \& Data Science, Middle Tennessee State University, Murfreesboro, TN 37132, USA. Email: \texttt{lt5b@mtmail.mtsu.edu}}\ \  and \
Dong Ye\thanks{Department of Mathematical Sciences and Center for Computational \& Data Science, Middle Tennessee State University, Murfreesboro, TN 37132, USA. Email: \texttt{dong.ye@mtsu.edu}}
}
\date{December 25 2026}

\begin{document}
	
\maketitle

\begin{abstract}
A classic result of Bondy shows that an $n$-vertex graph with minimum degree bigger than $n/2$ contains every cycle of length from $3$ to $n$, which implies that the graph also contains a 2-connected subgraph of any order from $3$ to $n$.  Kashima conjectured that the minimum degree condition could be lowered to $\sqrt{3n}$ for existence of a 2-connected subgraph of any order from $4$ to $n$. If the conjecture holds, the minimum degree bound would be optimal. Recently, Ozeki and Ueoro proved that a minimum degree at least $2n^{2/3}+6n^{1/3}+2$ can guarantee the existence of a 2-connected subgraph of every order from $4$ to $n$. In this paper, we show that an $n$-vertex graph with minimum degree at least $(1+\sqrt 7)\sqrt n$ contains a 2-connected subgraph of every order between $4$ and $n$. Furthermore, we show that it is polynomial time to find a 2-connected subgraph of any given order $\ell \in \{4,\ldots, n\}$ in a 2-connected $n$-vertex graph with minimum degree at least $(1+\sqrt 7)\sqrt n$. This updated version includes a proof of Kashima's conjecture with the assistant of ChatGPT. 
\end{abstract}

\section{Introduction}
All graphs considered in this paper are finite and simple. For notation and terminology not defined here, we refer the reader to \cite{Diestel2025}. A graph $G$ with $n$ vertices is called \emph{pancyclic} if $G$ contains a  $k$-cycle for any $k\in \{ 3,\ldots, n\}$. In 1971, Bondy~\cite{bondy1971} proved the following well-known result about graph pancyclicity.

\begin{Theorem}[Bondy~\cite{bondy1971}]
Let $G$ be a Hamiltonian graph with $n$ vertices and $m$ edges. If $m \ge \frac{n^2}{4}$, then $G$ is either pancyclic or $n$ is even and $G \cong K_{\frac{n}{2},\frac{n}{2}}$.
\end{Theorem}

Let $G$ be an $n$-vertex graph with minimum degree $\delta(G)$.  Bondy's result implies that if $\delta(G)\ge \lceil \frac{n}{2} \rceil + 1$, then $G$ contains  
a 2-connected subgraph of every order from $3$ to $n$, since every cycle is 2-connected. Mantel's Theorem~\cite{Mantel} shows that the minimum degree condition could not be weakened if a triangle is required. Excluding order three, Yin and Wu~\cite{yin2026}  proved that every $2$-connected $n$-vertex graph $G$ with $\delta(G)\ge \lceil\frac{n}{3}\rceil + 1$ contains a $2$-connected subgraph of any order from $4$ to $n$, which was improved to $\delta(G)\ge\lceil\frac{n}{4}\rceil + 2$ by Liu and Ning~\cite{liu2026}.  Recently, Yang~\cite{yang2026} proved that for any integer $q\ge 3$,  an $n$-vertex 2-connected graph $G$ with $\delta(G)>n/q$ has a $2$-connected subgraph of every order from $4$ to $n$ if $n$ is sufficiently large, which was conjectured by Liu and Ning~\cite{liu2026}. The result of Yang implies that the sharp lower bound for the minimum degree should be sublinear. The first sublinear bound was recently obtained by Ozeki and Ueoro~\cite{ozeki2026} as follows. 

\begin{Theorem}[Ozeki and Ueoro, ~\cite{ozeki2026}]
    Let $G$ be a $2$-connected graph of order $n$. If 
    \[\delta(G) \ge 2n^{2/3} + 6n^{1/3} + 2,\]
    then $G$ contains a $2$-connected subgraph of order $\ell$ for every $\ell \in \{4,5,\ldots,n\}$.
\end{Theorem}

Kashima constructed an infinite family of $2$-connected  $n$-vertex graphs $G$ with $\delta(G)= \sqrt{3n+1}-2$, which do not contain a 2-connected subgraph of every order between $4$ and $n$ (see \cite{ozeki2026}), and made the following conjecture.

\begin{Conjecture}[Kashima, \cite{ozeki2026}]\label{conj}
Every $2$-connected $n$-vertex graph $G$ with $\delta(G) \ge \sqrt{3n}$ contains a $2$-connected subgraph of order $\ell$ for every $\ell \in \{4,5,\ldots,n\}$.
\end{Conjecture}

If the above conjecture is true, the minimum degree bound is optimal. In this paper, we further improve the minimum degree bound and obtain an almost optimal bound that is optimal up to a constant factor. The following is our main result. 

\begin{Theorem}\label{thm:main}
Every $2$-connected $n$-vertex graph with minimum degree at least $(1 + \sqrt{7})\sqrt{n}$ contains a $2$-connected subgraph of order $\ell$ for every $\ell \in \{4,\ldots,n\}$. 
\end{Theorem}

The exponent of $n$ in Theorem~\ref{thm:main}  is the best possible based on Kashima's construction. The proof of our main theorem is constructive, which leads to a polynomial time algorithm to find these 2-connected subgraphs.   

\begin{Corollary}\label{cor:complexity}
Let $G$ be a 2-connected $n$-vertex graph with minimum degree at least $(1+\sqrt 7)\sqrt n$. For any integer $\ell\in \{4, \cdots, n\}$, it takes $O(n^3)$ time to find a 2-connected graph of order $\ell$. 
\end{Corollary}

In the next section, we prove Theorem~\ref{thm:main}, and in the final section,  we analyze the complexity of the algorithm. 

In order to solve Conjecture~\ref{conj}, we need to avoid using Lemma~\ref{lem:joint-paths}, in which the two paths needs roughly $2\sqrt{3n}$ vertices if $\delta(G)\ge \sqrt{3n}$. After submission of this manuscript to the arXiv, we use ChatGPT to explore a direct way using ear construction of 2-connected graphs to improve the bound. ChatGPT provides us Lemma~\ref{lem:shortest-X-path}, the key lemma to a complete solution of Conjecture~\ref{conj}. We include the proof in Section 3.

\section{Proof of main theorem}

In this section, we are going to prove our main result, Theorem~\ref{thm:main}.  First, we prove the following lemma, which provides a $2$-connected subgraph of small orders. 

\begin{Lemma}\label{lem:small-order}
Let $G$ be a 2-connected $n$-vertex graph with $\delta(G)\ge c\sqrt{n}$ where $c \ge \sqrt{3}$. Then $G$ contains a $2$-connected subgraph of every order $\ell$ with $4 \le \ell \le (c - \frac{1}{c})\sqrt{n} + 1$.
\end{Lemma}
\begin{proof}
Let $u$ be a vertex of $G$, and denote the neighborhood of $u$ in $G$ by $N_G(u)$.  
    
For a vertex $v \in N_G(u)$, define \[A_i(v):= \big \{ x | x\in N_G(v)\backslash \{u\} \mbox{ and } |N_G(x)\cap N_G(u)|=i \big \} ,\]  and let $a_i(v)=|A_i(v)|$, the number of neighbors of $v$, other than $u$, that have exactly $i$ neighbors in $N_G(u)$. Then, for $i\ne j$, $A_i(v)\cap A_j(v)=\emptyset$ and $\cup_{i\ge 1} A_i(v)=N_G(v)\backslash \{u\}$. Let $v, v'\in N_G(u)$ be two different vertices. Then $A_1(v)\cap A_1(v')=\emptyset$, and for $x \in A_2(v)\cap A_2(v')$, $N_G(x)\cap N_G(u)= \{v,v'\}$. Hence a vertex $x\in A_2(v) \cap A_2(v')$ is counted once in $a_2(v)$ and once in $a_2(v')$. Therefore, the following inequality holds
\[\sum_{v\in N_G(u)} \left(a_1(v) + \frac{1}{2}a_2(v)\right)  \le |V(G)\backslash \{u\}|= n-1. \]
Hence there exists a vertex $v_0 \in N_G(u)$ such that 
\begin{equation}
a_1(v_0) + \frac{1}{2}a_2(v_0) \le \frac{n-1}{|N_G(u)|} \le \frac{n-1}{c\sqrt{n}}.
\end{equation}
The last inequality above holds because $|N_G(u)|\ge \delta(G)\ge c\sqrt{n}.$ 

Then, it follows from (1) that $a_1(v_0)\le \frac{n-1}{c\sqrt{n}}$ and $\frac 1 2 a_2(v_0)\le \frac{(n-1)}{c\sqrt n }$.
Hence,
\[|\cup_{i\ge 2} A_i(v_0)| = |N_G(v_0)| - 1 - a_1(v_0) \ge c\sqrt{n} - 1 - \frac{n-1}{c\sqrt{n}} > 0,\]
and 
\begin{align*}
|\cup_{i\ge 3} A_i(v_0)| &\ge |N_G(v_0)| - 1 - (a_1(v_0)+\frac 1 2 a_2(v_0))-\frac 1 2 a_2(v_0)\\
& \ge c\sqrt{n} - 1 - \frac{2(n-1)}{c\sqrt{n}} \\
&> 0.
\end{align*}
The last inequality above holds since $c\ge \sqrt 3$ and $n\ge 4$. So $\cup_{i\ge 3}A_i(v_0)\ne \emptyset$. Hence $v_0$ has a neighbor different from $u$, which has at least three neighbors in $N_G(u)$.

Let  $\cup_{i\ge 2}A_i(v_0)= \{x_1,x_2,\ldots, x_t\}$, where $x_1$ has at least three neighbors in $N_G(u)$. Choose two distinct vertices $y_1, y_2 \in N_G(x_1) \cap N_G(u)$ other than $v_0$. Then $H := uv_0x_1y_1u$ is a $4$-cycle, and hence a $2$-connected subgraph of order exactly $4$ in $G$.  We next extend the subgraph $H$ by adding these $x_i$ to $H$. Note that, every $x_i$ has at least two neighbors in $N_G(u)$ and one of them is $v_0$. Let the other one be $x$, then attach the $4$-cycle $uv_0x_ixu$ to $H$ along the edge $uv_0$, and the new resulting graph is 2-connected. In order to show every order $\ell$ between $4$ and $(c - \frac{1}{c})\sqrt{n} + 1$ can be constructed, we use $y_2$ as a flexible vertex to adjust the order. In the following process, either $y_2\notin H$ or $y_2$ is the last vertex added to $H$, which means $H-\{y_2\}$ is 2-connected in every step of the construction.  
 
The vertices $x_2,\ldots, x_t$ and $y_2$ can be added to $H$ by recursively applying the following procedure which increases the order of $H$ by exactly one:  \\
{\bf Case~1:} $y_1$ is a neighbor of $x_i$. Since $H$ is 2-connected and $x_i$ has two neighbors $v_0$ and $y_1$ in $H$, the new subgraph $H:=H\cup \{uv_0x_iy_1u\}$ is 2-connected, whose order increases exactly one by adding the vertex $x_i$. \\
{\bf Case~2:} $y_1$ is not a neighbor of $x_i$. Then $x_i$ has a neighbor $x_i'\in N_G(u)\backslash \{v_0, y_1\}$. If $x_i'\in H$,  then $x_i$ has two neigbhors in $H$. Then the new subgraph $H:=H\cup \{uv_0x_ix_i'u\}$ is 2-connected, whose order increases exactly one by adding the vertex $x_i$. If $x_i'\notin H$ and $y_2\notin H$, update $H:=H\cup \{uv_0x_1y_2u\}$, whose order increases exactly one by adding the vertex $y_2$.  If $x_i'\notin H$ and $y_2\in H$, then $y_2$ is the last vertex added to $H$. Hence $H-\{y_2\}$ is 2-connected. Then the new subgraph $H:=(H-\{y_2\})\cup \{uv_0x_ix_i'u\}$ is 2-connected, whose order increases exactly one by adding two vertices $x_i$ and $x_i'$ and removing one vertex $y_2$.

It follows from the process that all graphs generated during the process are 2-connected, and the final graph $H$ contains all vertices of $\cup_{i\ge 2}A_i(v_0)$ and $u, v_0$. Hence  
\[ |V(H)| \ge |\cup_{i\ge 2}A_i(v_0)|+2\ge  c\sqrt{n} - \frac{n-1}{c\sqrt{n}} + 1 \ge (c - \frac{1}{c})\sqrt{n} + 1.\]
Note that, in each step of the process, the order of the 2-connected subgraph $H$ increases exactly one. Hence $G$ contains a  $2$-connected subgraph of every order between $4$ and $(c - \frac{1}{c})\sqrt{n} + 1$. This completes the proof.
\end{proof}

The proof of Lemma~\ref{lem:small-order} provides an algorithm to construct a 2-connected subgraph with order between $4$ and $(c-\frac 1 c)\sqrt n+1$. It takes $O(n)$ time to find all neighbors of a vertex. Starting at any given vertex $u$, it takes $O(n^3)$ steps to find the vertex $v_0$ and $A_i(v_0)$ for all $i\ge 1$. To construct a 2-connected subgraph with order between $4$ and $(c-\frac 1 c)\sqrt n+1$, the construction process takes at most $O(n)$ step. Therefore, it takes at most $O(n^3)$ time to find such a 2-connected subgraph. So the following corollary holds. 

\begin{Corollary}\label{cor:small-order}
Let $G$ be a 2-connected $n$-vertex graph with $\delta(G)\ge c\sqrt{n}$ where $c\ge \sqrt 3$. For any $4\le k\le (c-\frac 1 c) \sqrt n+1$, it takes $O(n^3)$ time to find a 2-connected subgraph of order $k$. 
\end{Corollary}

In order to find 2-connected subgraphs of order larger than the upper bound in Lemma~\ref{lem:small-order}, we need the following lemma.

\begin{Lemma}[Ozeki and Ueoro, \cite{ozeki2026}]\label{lem:joint-paths}
    Let $G$ be a $2$-connected graph, and let $X,Y \subseteq V(G)$ be disjoint sets with $|X|, |Y| \ge 2$. Then there exist two vertex-disjoint paths $P_1$ and $P_2$ such that, for each $i \in \{1,2\}$, $P_i$ connects a vertex of $X$ to a vertex of $Y$ and contains no other vertex of $X\cup Y$, and
    \[|V(P_i)| \le \frac{3|V(G)| - 6}{\delta(G)}.\]
\end{Lemma}

We are now ready to prove our main theorem.
\begin{proof}[Proof of Theorem~\ref{thm:main}]
    Let $G$ be a $2$-connected $n$-vertex graph with minimum degree at least $(1+\sqrt{7})\sqrt{n}$. We prove inductively on the order $\ell$ of the $2$-connected subgraphs.
    \medskip

If $4 \le \ell \le \lceil\sqrt{7n}\rceil$, applying Lemma~\ref{lem:small-order} with $c=1+\sqrt 7$, then $G$ contains a 2-connected subgraph of every order from $4$ to $(1+\sqrt{7} - \frac{1}{1+\sqrt{7}})\sqrt{n} + 1$ which is  at least $ \sqrt{7n} + 1 \ge \lceil\sqrt{7n}\rceil$. \medskip

In the following, assume $\lceil\sqrt{7n}\rceil + 1 \le \ell \le n$, and assume that $G$ contains a $2$-connected subgraph of every order from $4$ to $\ell - 1$. 
Let $r = \lceil\sqrt{7n}\rceil - 3$. Then $4 \le \ell - r < \ell$. So by the inductive hypothesis, there exists a $2$-connected subgraph $X$ of order $\ell - r$.  

If $G-X$ has a vertex $v$ with two neighbors in $X$, then extend $X$ to include $v$ together with the edges joining $v$ to its neighbors in $X$. The resulting graph is 2-connected and its order increases exactly one. If this process could be repeated $r$ times, then the resulting graph is 2-connected and has $\ell$ vertices. We have a desired 2-connected subgraph. Otherwise, let $X'$ be the resulting 2-connected subgraph with $|V(X')|<\ell \le n$. Let $Q=G-V(X')$. Then every vertex of $Q$ has at most one neighbor in $X'$. Hence, the minimum degree of $Q$ satisfies
\[\delta(Q)\ge (1+\sqrt 7)\sqrt n-1.\]
Since $n\ge 4$, it holds that $\delta(Q)\ge 2\sqrt n\ge 2\sqrt{|V(Q)|}$. Applying Lemma~\ref{lem:small-order} to $Q$ with $c=2$, $Q$ contains a 2-connected subgraph $Y$ of order $\lceil \sqrt n \rceil\le (2-\frac 1 2)\sqrt n+1$.

For each vertex $v \in Y$, let $N_{Q-Y}(v)$ be the set of neighbors of $v$ in $Q-V(Y)$. Since $v$ has at most $|V(Y)|-1$ neighbors in $Y$,  it follows from $\delta(Q)\ge (1+\sqrt 7)\sqrt n-1$ and $|V(Y)|=\lceil \sqrt n\rceil$ that
\begin{equation}\label{eq:Q-Y}
|N_{Q-Y}(v)| \ge \delta(Q) - (|V(Y)| - 1) \ge (1+\sqrt{7})\sqrt n -\lceil \sqrt n\rceil.
\end{equation}
Let $A_i(v)=\{x | x\in N_{Q-Y}(v) \mbox{ and } |N_G(x)\cap Y|=i \}$. Then $A_1(v)$ is the set of vertices in $N_{Q-Y}(v)$ having a unique neighbor in $Y$ that is $v$. For two different vertices $u$ and $v$ of $Y$, it holds that $A_1(u)\cap A_1(v)=\emptyset$.  
Hence, we have
\[\sum_{v\in Y} |A_1(v)| \le |Q - V(Y)| < n - |V(Y)|.\]
Thus there exists a vertex $v_0 \in Y$ such that 
\begin{equation}\label{eq:A1}
|A_1(v_0) | < \frac{n-|V(Y)|}{|V(Y)|} \le \sqrt{n} - 1.
\end{equation}
The last inequality in~(\ref{eq:A1}) holds because $|V(Y)|= \lceil \sqrt n\rceil \ge \sqrt n$. Let $Y'$ be the subgraph induced by vertices of $Y$ together with all vertices in $\cup_{i\ge 2}A_i(v_0)$. Since every vertex $x$ in $\cup_{i\ge 2}A_i(v_0)$ has at least two neighbors in $Y$, $Y'$ is $2$-connected. By Inequalities~(\ref{eq:Q-Y}) and (\ref{eq:A1}), we have 
\begin{equation}\label{eq:Y'}
\begin{split}
|V(Y')| &= |V(Y)| + |\cup_{i\ge 2} A_i(v_0)|=|V(Y)|+|N_{Q-Y}(v_0)| - |A_1(v_0)| \\
           &> \lceil \sqrt n\rceil  +(1+\sqrt{7})\sqrt n -\lceil \sqrt n\rceil -(\sqrt n -1) \\
           &=\sqrt{7n} + 1.
           \end{split}
\end{equation}

By Lemma \ref{lem:joint-paths}, there exist two disjoint paths $P_1$ and $P_2$ joining $X$ and $Y$ such that $|V(P_i)| \le \frac{3n - 6}{\delta(G)}$ for $i \in \{1,2\}$. Therefore, 
\[|V(P_1)| + |V(P_2)| \le \frac{6n-12}{(1+\sqrt{7})\sqrt{n}} < \frac{6}{1+\sqrt{7}}\sqrt{n} = (\sqrt{7} - 1)\sqrt{n}.\]
Let $H = X \cup Y \cup P_1 \cup P_2$. Then $H$ is $2$-connected since both $X$ and $Y$ are $2$-connected and are connected by two disjoint paths $P_1$ and $P_2$. Moreover,
\begin{align*}   
|V(H)| &= |V(X) \cup V(Y) \cup V(P_1) \cup V(P_2)| =|V(X)|+|V(Y)|+|V(P_1)|+|V(P_2)|-4\\
          &< (\ell - r) + \lceil\sqrt{n}\rceil + (\sqrt{7} - 1)\sqrt{n} - 4 \\
          &\le \ell - r + \sqrt{7n} - 3 \\
           &\le  \ell
\end{align*}
Now, extend $H$ by adding vertices $x$ from $\cup_{i\ge 2} A_i(v_0) \backslash V(H)$ together with the edges joining $x$ and its neighbors in $Y$. Since every vertex $x$ has at least two neighbors in $Y$, the resulting graph is 2-connected. Since $V(Y')=V(Y)\cup (\cup_{i\ge 2}A_i(v_0)$ and the internal vertices of $P_1$ and $P_2$ cannot belong to $X$ but maybe $Y'$, it follows from Inequality~(\ref{eq:Y'}) that $|V(Y')|\ge \sqrt{7n}+2$ and hence 
\begin{align*}   
|V(X) \cup V(Y') \cup V(P_1) \cup V(P_2)| &\ge |V(X)|+|V(Y')|-4\\
          &\ge (\ell - r) + \sqrt{7n}+2 - 4 \\
          &\ge \ell - r + \sqrt{7n} - 2 \\
           &\ge \ell
\end{align*}
The inequality implies that there are enough vertices in $\cup_{i\ge 2} A_{i}(v_0)\backslash V(H)$ which can be added to $H$ to create a 2-connected subgraph of $G$ with order $\ell$. Therefore, $G$ has a 2-connected subgraph of order $\ell$. Recursively, we can construct a 2-connected subgraph of every order between $4$ and $n$. This completes the proof of Theorem~\ref{thm:main}.
\end{proof}

\section{Proof of Kashima's Conjecture}

In this section, we include a new lemma discovered by ChatGPT, which leads to a complete proof of Conjecture~\ref{conj}. Instead of adding two disjoint paths from Lemma~\ref{lem:joint-paths}, we add one $X$-path where an {\em $X$-path} (or {\em $X$-ear}) is a path with two end vertices in $X$ but all interior vertices are not in $X$. To find a 2-connected subgraph with precise order, we need enough removable vertices in a 2-connected subgraph constructed in the previous step to adjust the order when we add an $X$-path.  

A vertex $v$ of a 2-connected graph $G$ is {\em removable} if $G-v$ is 2-connected. Let $\{u,v\}$ be a 2-cut of $G$.  A pair $(G_1, G_2)$ of proper induced subgraphs of $G$ is a {\em 2-separation} if $G = G_1\cup  G_2$ and $V(G_1\cap G_2) =\{u,v\}$.  
The operation of {\em splitting} $G$ along 2-cut $\{u,v\}$  is replacing $G$ by $G_1$ and $G_2$ and adding the edge $uv$ to $G_1$ and $G_2$ if $uv\notin E(G)$. Note that if $uv\in E(G)$, then $uv\in G_i$ for both $i\in \{1,2\}$. Let $\mathcal F$ be the family of final graphs obtained by successively applying the splitting operation. Then every graph in $\mathcal F$ is either a triangle or 3-connected. Using Tutte's decomposition theorem for 2-connected graphs (cf. Chapter 11 in \cite{Tutte1966}), we have the following properties of removable vertices in 2-connected graphs.


\begin{Lemma}\label{lem:2-decomposition}
Let $G$ be a $2$-connected graph, and let $\mathcal F$ be the family of graphs obtained by successively splitting $G$ along $2$-cuts until no $2$-cut remains. Then the following hold:
\begin{enumerate}
\renewcommand{\labelenumi}{\textup{(\roman{enumi})}}
\setlength{\itemsep}{2pt}
\setlength{\parskip}{0pt}
\item\label{part:ear-edges}  Let $F\in\mathcal F$ be a graph of maximum order $m$. If $G$ has at most two removable
vertices, then
\begin{equation}\label{eq:ear-edges}
 2|E(G)|\le (m+1)|V(G)|-\frac{m^2-m+6}{2}.
\end{equation}
Furthermore, if $m\ge 4$, then at least $\frac{m-2}{2}$ vertices of
$G-V(F)$ have degree two in $G$.

\item\label{part:ear-removable} For any $S\subsetneq V(G)$ with $|S|\ge 2$,
if $d_G(w)\ge 3|S|$ for every $w\in V(G)\setminus S$, then $G$ has a
removable vertex in $V(G)\setminus S$.
\end{enumerate}
\end{Lemma}

\begin{proof} 
Let $G$ be a 2-connected graph. If $G$ is 3-connected, the lemma holds trivially because $\mathcal F=\{G\}$ and every vertex is removable. So in the following, assume that $G$ has a 2-cut. Let $\mathcal F$ be the family of final graphs after applying the splitting operations recursively. Then every graph of $\mathcal F$ does not have a 2-cut separating the graph into two non-empty subgraphs. Hence it is either a triangle or 3-connected.

Construct a tree $T$ with vertex set $\mathcal F$ by reversing the splitting operations. Starting with a one-vertex tree for each graph of
$\mathcal F$, at each step we join the two disjoint trees by an edge between two graphs $F$ and $F'$ if $V(F)\cap V(F')$ is a 2-cut of $G$. Since $G$ is 2-connected, this process constructs a tree $T$ in which all graphs of $\mathcal F$ containing a common vertex of $G$ induce a subtree of $T$.

Let $w$ belong only to $F\in \mathcal F$. Then $d_G(w)=d_F(w)$. If $F$ is a triangle, then $d_G(w)=d_F(w)=2$. If $G$ is not a triangle, then $F$ is 3-connected and $d_G(w)=d_F(w)>2$.  Since $w$ belongs only to $F$, it does not belong to any 2-cut. Hence $G-w$ is 2-connected. So $w$ is removable in $G$.


Since each splitting operation increases the total number of edges of all subgraphs in $\mathcal F$ by at least one. Hence, 
\[|E(G)|\le \sum_{F\in\mathcal F}|E(F)|-(|\mathcal F| -1) \le \sum_{F\in \mathcal F} {|V(F)| \choose 2}-(|\mathcal F| -1).\]
Therefore, 
\begin{equation}\label{eq:edge-bound}
2|E(G)|\le 2+\sum_{F\in\mathcal F}(|V(F)|+1)(|V(F)|-2).
\end{equation}

\noindent (i)\quad If $m=3$, it follows from inequality (\ref{eq:edge-bound}) that $2|E(G)|\le 2+4(|V(G)|-2)=4|V(G)|-6$, and hence (i) holds. So assume that $m\ge 4$. 

Let $T$ be a tree constructed above and let $F\in \mathcal F$ of order $m$. Then $F$ is 3-connected. Choose $F$ as a root of $T$, and let $c$ be the number of children of $F$ in $T$. Denote by $p$ the number of vertices of $F$ which do not belong to any other graphs in $\mathcal{F}$. Since $F$ is $3$-connected, all these $p$ vertices are removable in $G$. Hence $p\le 2$. Each of the other $m-p$ vertices of $F$ belongs to at least one child of $F$, and each child has exactly two vertices in common with $F$. Hence $m-p\le 2c$.

Note that $T$ has at least $c$ leaves different from $F$. Let $q$ and $r$ be the numbers of leaves of $T$ different from $F$ that are triangles and $3$-connected graphs, respectively. Clearly, $q+r\ge c$. Every $3$-connected leaf contains  at least four vertices, of which at least two belong to no other members of $\mathcal F$ and hence are removable in $G$. Hence $p+2r\le 2$. It follows that
\[
 q\ge c-r\ge\frac{m-p}{2}-\frac{2-p}{2}
 =\frac{m-2}{2}.
\]
Each of these $q$ triangles contains a vertex of degree two in $G$ which belongs to no other graphs in $\mathcal{F}$. Therefore, $G-V(F)$ has at least $\frac{m-2}{2}$ degree-two vertices of $G$. By~\eqref{eq:edge-bound}, we have
\[
\begin{aligned}
 2|E(G)|&\le 2+4q+(m+1)(|V(G)|-2-q)\\
 &\le 2+(m+1)(|V(G)|-2)-\frac{(m-3)(m-2)}{2}\\
 &=(m+1)|V(G)|-\frac{m^2-m+6}{2}.
\end{aligned}
\]
This completes the proof of (i).

\medskip

\noindent (ii) \quad Let $S\subsetneq V(G)$ with $|S|\ge 2$ such that $d_G(w)\ge 3|S|$ holds for any $w\in V(G)\setminus S$.  Suppose to the contrary that no vertex of $V(G)\setminus S$ is removable in $G$. 

Let $T$ be rooted at a graph $F_0$ containing a vertex of $S$. For each $F\in\mathcal{F}\setminus\{F_0\}$, let $F'$
be the parent of $F$ in $T$, and let $A(F)=V(F)\setminus V(F')$.
Let $A(F_0)=V(F_0)$. Since the graphs containing any given vertex of
$G$ induce a subtree of $T$, the sets $A(F)$, $F\in\mathcal{F}$,
form a partition of $V(G)$.

Choose $F \in\mathcal{F}$ such that $A(F)\setminus S\ne\emptyset$ and the distance between $F$ and $F_0$ in $T$ is as large as possible. Let $w\in A(F)\setminus S$. By the choice of $F$, every graph $F'$ in the subtree rooted at $F$ other than $F$ satisfies
$\emptyset\ne A(F')\subseteq S$. Since $A(F_0)$ contains a vertex of $S$, $F$ has at most $|S|-1$ children in $T$.

Note that all graphs of $\mathcal F$ containing $w$ are in the subtree rooted at $F$. Since $w\in A(F)$ and the members containing $w$ induce a subtree of $T$, every member containing $w$ lies in the subtree rooted at $F$. Since every edge of $G$ belongs to some member of $\mathcal F$ and only vertices of $S$ are added below $F$, we have
$N_G(w)\setminus S\subseteq V(F)$.
If $F$ is a triangle, then $d_G(w)\le |S|+2<3|S|$, a contradiction. Thus $F$ is $3$-connected. If a vertex of $A(F)\setminus S$ belongs to no child of $F$, then it belongs only to $F$ and hence is removable in $G$, a contradiction. So each vertex of $A(F)\setminus S$ belongs to at least one child of $F$. Hence $|A(F)\setminus S|\le 2(|S|-1)$. As $F$ has at
most two vertices outside $A(F)$, it follows that
\[
 d_G(w)\le |V(F)\setminus S|-1+|S|
 \le 2(|S|-1)+2-1+|S|=3|S|-1,
\]
a contradiction. This completes the proof of (ii).
\end{proof}

Let $X$ be a 2-connected subgraph of $G$ and $P$ be an $X$-path. Then $X\cup P$ is a 2-connected subgraph of $G$.  The following lemma was proved by ChatGPT, to extend the range of orders given in Lemma~\ref{lem:small-order}.

\begin{Lemma}\label{lem:shortest-X-path}
Let $G$ be a $2$-connected $n$-vertex graph with minimum degree $d=\delta(G)\ge \sqrt{3n}$, and let $X$ be a $2$-connected induced subgraph of $G$ of order $k$ with $\frac{\delta(G)}{2}<k<n$. Let $P=ux_1x_2\cdots x_sv$ be a shortest $X$-path in $G$. Then there exist $s-1$ distinct vertices $v_1,v_2,\ldots,v_{s-1}$ in $V(X)\setminus\{u,v\}$ such that $X-\{v_1,v_2,\ldots,v_i\}$ is $2$-connected for every $i\in\{1,2,\ldots,s-1\}$. Consequently, $X\cup P$ contains a $2$-connected subgraph of order $\ell$ for every $\ell\in\{k,k+1,\ldots,k+s\}$.
\end{Lemma}

\begin{proof}
If $s=1$, then $X\cup P$ is a $2$-connected subgraph of order $k+1$ and the lemma holds.

So in the following, assume that $s\ge 2$. Let $Q=G-V(X)$. Since $P$ is a shortest $X$-path, every vertex of $Q$ has at most one neighbor in $X$. Hence
\begin{equation}\label{eq:ear-Q}
 \sum_{w\in V(X)}|N_G(w)\cap V(Q)|\le |V(Q)|=n-k
 \quad\mbox{and  }\quad \delta(Q)\ge \delta(G)-1.
\end{equation}

\medskip First, we assume that $2\le s\le 3$. Starting with $X$, delete a removable vertex different from $u$ and $v$
in each step. If this process can be repeated $s-1$ times, then we have the desired vertices. Otherwise, assume that the process stops after deleting $t$ vertices, where $0\le t\le s-2\le 1$. Let $H$ be the resulting $2$-connected graph and let $h=|V(H)|$. Then $h=k-t\ge \frac{d}{2}$ satisfies $(1-t)h+t\ge 1$, and no vertex of $H$ other than $u$ and $v$ is removable. Hence $H$ has at most two removable vertices.

For any vertex $w\in V(H)$, since $w$ has at most $t$ neighbors in $V(X)\setminus V(H)$, we have
\[
 |N_G(w)\cap V(Q)|\ge d-t-d_H(w).
\]
It follows from Inequality~\eqref{eq:ear-Q} that
\begin{equation}\label{eq:ear-degrees}
 n-k\ge\sum_{w\in V(H)}|N_G(w)\cap V(Q)|
 \ge (d-t)h-2|E(H)|.
\end{equation}

Let $F$ and $m$ be as in (i) of Lemma~\ref{lem:2-decomposition}. We first show that $m\le d-1$. Suppose to the contrary that $m\ge d$. Since $d^2\ge 3n\ge 3(d+1)$, we have $d\ge 4$. By (i) of Lemma~\ref{lem:2-decomposition}, there are at least $\frac{m-2}{2}$ vertices of $H-V(F)$ having degree two in $H$. Let $q$ be the number of these vertices. Then $h\ge m+q$ and each of these $q$ vertices has at least $d-t-2$ neighbors in $Q$. By Inequality~\eqref{eq:ear-Q}, we have
\[
\begin{aligned}
 n&\ge k+q(d-t-2)=h+t+q(d-t-2)\\
  &\ge m+q(d-2)\ge m+\frac{(m-2)(d-2)}{2}\\
  &\ge 2+\frac{d(d-2)}{2}
   =\frac{d^2}{3}+\frac{(d-3)^2+3}{6}>\frac{d^2}{3},
\end{aligned}
\]
a contrary to $d\ge \sqrt{3n}$. Hence $m\le d-1$.

Since $k=h+t$ and $t\le 1$, it follows from
Inequalities~\eqref{eq:ear-edges} and~\eqref{eq:ear-degrees} that
\[
\begin{aligned}
 n&\ge (d-t+1)h+t-2|E(H)|\ge (d-m-t)h+t+\frac{m^2-m+6}{2} =(d-m-1)h+(1-t)h+t+\frac{m^2-m+6}{2}.
   \end{aligned}
\]
 Since $t\in \{0,1\}$, we have $(1-t)h+t=h\ge 1$ if $t=0$ and $(1-t)h+t=1$ if $t=1$.  Hence
  \[
\begin{aligned}
  n&\ge (d-m-1)h+\frac{m^2-m+6}{2}+1\\
   &\ge \frac{d}{2}(d-m-1)+\frac{m^2-m+8}{2}\\
  &=\frac{d^2}{3}
    +\frac1 2\left(m-\frac{d+1}{2}\right)^2
    +\frac{(d-9)^2} {24}  +\frac 1 2\\
   &>\frac{d^2}{3},
\end{aligned}
\]
where the second inequality holds since  $h\ge \frac{d}{2}$. This contradicts $d\ge \sqrt{3n}$ again. Hence the process can be repeated $s-1$ times.

\medskip
In the following, we assume that $s\ge 4$. Let
\[
 B=\{w\in V(X)\mid N_G(w)\cap V(Q)\ne\emptyset\}
 \quad\mbox{and}\quad b=|B|.
\]
Since $u,v\in B$, we have $b\ge 2$. For each vertex $w\in B$, choose a neighbor $y_w$ of $w$ in $Q$. For a vertex $y\in V(Q)$, let $N_Q[y]=N_Q(y)\cup\{y\}$. We claim that for any two different vertices $w,w'\in B$,
\[
 N_Q[y_w]\cap N_Q[y_{w'}]=\emptyset.
\]
Otherwise, there is a path of length at most two in $Q$ joining $y_w$ and $y_{w'}$. Adding the edges $wy_w$ and $w'y_{w'}$ to this path, we obtain an $X$-path with at most three internal vertices, contrary to the choice of $P$. Since $\delta(Q)\ge d-1$, we have
\begin{equation}\label{eq:ear-boundary}
 n-k=|V(Q)|\ge\sum_{w\in B}|N_Q[y_w]|\ge bd.
\end{equation}
Hence $b\le\frac{n-k}{d}<\frac{d}{3}<k$. So there exists a vertex of $X$ having all its neighbors in $X$, which implies that $k\ge d+1$.

In the following, we show that
\begin{equation}\label{eq:ear-packing}
 n-k\ge d\left(b-2+\left\lceil\frac{s}{3}\right\rceil\right).
\end{equation}
If $s=4$ or $5$, then Inequality~\eqref{eq:ear-packing} follows directly from Inequality~\eqref{eq:ear-boundary}. So assume that $s\ge 6$. Let
\[
 A=\{x_i\mid 1\le i\le s\mbox{ and }i\equiv 1\pmod 3\}.
\]
Then $|A|=\lceil s/3\rceil$. Since $P$ is a shortest $X$-path, $x_1x_2\cdots x_s$ is a shortest path in $Q$ joining $x_1$ and $x_s$. Hence for any two different vertices $x_i,x_j\in A$, the distance between $x_i$ and $x_j$ in $Q$ is $|i-j|\ge 3$, and so $N_Q[x_i]\cap N_Q[x_j]=\emptyset$.

For any $x_i\in A$ and $w\in B\setminus\{u,v\}$, we further have $N_Q[x_i]\cap N_Q[y_w]=\emptyset$. Otherwise, there exists a path
of length at most two in $Q$ joining $y_w$ and $x_i$. Let $z$ be an end vertex of $P$ such that the subpath of $P$ from $x_i$ to $z$ has length $\min\{i,s+1-i\}$. Adding the edge $wy_w$ and this subpath, we obtain a $(w,z)$-walk of length at most
\[
 1+2+\min\{i,s+1-i\}\le 3+\left\lfloor\frac{s+1}{2}\right\rfloor<s+1.
\]
The last inequality holds since $s\ge 6$. Since all internal vertices of the walk are in $Q$ and $w\notin\{u,v\}$, the walk contains an $X$-path shorter than $P$, a contradiction. Therefore,
\[
 n-k\ge\sum_{w\in B\setminus\{u,v\}}|N_Q[y_w]|
          +\sum_{x_i\in A}|N_Q[x_i]|
 \ge d\left(b-2+\left\lceil\frac{s}{3}\right\rceil\right).
\]
This proves Inequality~\eqref{eq:ear-packing}.

Since $k\ge d+1$ and $d\ge\sqrt{3n}$, it follows from Inequality~\eqref{eq:ear-packing} that
\[
 \frac{d^2}{3}\ge n\ge d+1+
 d\left(b-2+\left\lceil\frac{s}{3}\right\rceil\right)
 >d\left(b-1+\frac{s}{3}\right).
\]
Hence $d>3b+s-3$. Since $d$, $b$ and $s$ are integers, we have
\begin{equation}\label{eq:ear-final}
 d-s+2\ge 3b.
\end{equation}

Starting with $X$, we delete only vertices in $V(X)\setminus B$. Assume that $t$ vertices have been deleted, where $0\le t\le s-2$,
and let $H$ be the resulting $2$-connected graph. By Inequality~\eqref{eq:ear-final}, we have
\[
 |V(H)|=k-t\ge d+1-t\ge d-s+3\ge 3b+1.
\]
So $B\subsetneq V(H)$. For every $w\in V(H)\setminus B$, all neighbors of $w$ in $G$ belong to $X$. Hence
\[
 d_H(w)\ge d-t\ge d-s+2\ge 3b.
\]
Applying (ii) of Lemma~\ref{lem:2-decomposition} to $H$ with $S=B$, we obtain a vertex $v_{t+1}\in V(H)\setminus B$ such that $H-v_{t+1}$ is $2$-connected. Since $u,v\in B$, the resulting graph still contains both $u$ and $v$. Therefore, this process can be repeated $s-1$ times.

In both cases, let $X_0=X$ and $X_i=X-\{v_1,v_2,\ldots,v_i\}$ for $i\in\{1,2,\ldots,s-1\}$. Since each $X_i$ is $2$-connected and contains both end vertices of $P$, $X_i\cup P$ is $2$-connected and
\[
 |V(X_i\cup P)|=|V(X_i)|+s=k+s-i.
\]
Hence $X\cup P$ contains a $2$-connected subgraph of every order between $k$ and $k+s$. This completes the proof.
\end{proof}

Now, we are ready to prove Conjecture~\ref{conj}.

\begin{proof}[Proof of Conjecture~\ref{conj}]
  Let $G$ be a $2$-connected $n$-vertex graph with minimum degree at least $)\sqrt{3n}$. Using Lemma~\ref{lem:small-order}  with $c=\sqrt 3$,  $G$ contains a 2-connected subgraph of every order from $4$ to  $ \frac 2 3 \sqrt{3n} + 1$. \medskip
 
Suppose to the contrary that the conjecture fails for $G$. Let $\ell$ be the least integer in $\{4,\ldots,n\}$ for which $G$ has no
$2$-connected subgraph of order $\ell$. Then $\ell> \frac 2 3 \sqrt{3n} + 1$. By the choice of $\ell$, $G$ has a $2$-connected induced subgraph $X$ of order $\ell-1$ and every vertex of $G-V(X)$ has at most one neighbor in $X$. Hence the number of edges between $X$ and $G-V(X)$ is at most $n-V(X)$, but at least $|V(X)|(\delta(G)-(|V(X)|-1))$. Therefore, 
\[ n\ge n-|V(X)|\ge |V(X)|(\delta(G)-|V(X)|+1).\]
It follows from the above inequality and $|V(X)|=\ell -1> \frac 2 3 \sqrt{3n}$ that $|V(X)|>\frac{\delta(G)} 2$. Hence 
\[
\frac {\delta(G)} 2 <  |V(X)|=\ell-1<n.
\]
Since $G$ is $2$-connected, every component of $G-V(X)$ has at least two distinct neighbors in $X$. Thus $G$ has an $X$-path. Let $P$ be a shortest $X$-path. By Lemma~\ref{lem:shortest-X-path}, $X\cup P$ contains a $2$-connected subgraph of order $|V(X)|+1=\ell$, a contradiction. This completes the proof.
\end{proof}

\section{Concluding remark}\label{sec:concluding}

In this section, we are going to analyze the complexity of the constructive proof. Let $G$ be an $n$-vertex graph with minimum degree at least $(1+\sqrt 7)\sqrt n$. The proof of Lemma~\ref{lem:small-order} provides a polynomial time algorithm to construct a 2-connected subgraphs for any order $\ell$ between $4$ and $\lceil \sqrt{7n} \rceil$. 

For a large order $\ell$, we need Lemma~\ref{lem:joint-paths} due to Ozeki and Ueoro~\cite{ozeki2026}. In the proof of Lemma~\ref{lem:joint-paths}, Ozeki and Ueoro chose two vertex-disjoint paths $P_1$ and $P_2$ from $X$ to $Y$ such that $|V(P_1)| + |V(P_2)|$ is minimum, and proved that both of the paths satisfy the bound. 

Let $D$ be a digraph with a source $s$ and a sink $t$. Assume that $D$ has $n$ vertices and $m$ arcs, and every arc $uv$ of $D$ has a non-negative cost $c(uv)$. The cost of a directed $(s,t)$-path $P$ is defined by $c(P):=\sum_{e\in E(P)} c(e)$ where $E(P)$ is the set of all arcs of $P$. In 1974, Suurballe~\cite{suurballe1974} gave an algorithm to find two internally disjoint directed $(s,t)$-paths with minimum total cost, which runs $O(n^2\log n)$ time. The algorithm was later improved by Surrballe and Tarjan~\cite{suurballe1984} to run $O(m\log_{1+m/n} n)$ time and use $O(m)$ space. 
 
Combining Lemma~\ref{lem:joint-paths} and the result of Surrballe and Tarjan~\cite{suurballe1974,suurballe1984}, we have the following proposition.

\begin{prop}\label{prop:algorithm}
Let $G$ be a $2$-connected $n$-vertex graph with $m$ edges, and let $X,Y \subseteq V(G)$ be disjoint sets with $|X|, |Y| \ge 2$. It takes $O(m\log_{2m/n} n)$ time to find two disjoint paths $P_1$ and $P_2$ from $X$ to $Y$ and internally disjoint from $X\cup Y$  such that 
\[|V(P_i)|\le \frac{3n-6}{\delta(G)} \ \ \mbox{ for both } i\in \{1,2\}. \]
\end{prop}
\begin{proof}
Construct an auxiliary directed graph $D$ from $G$. Replace each edge of $G$ with a pair of arcs of opposite directions, and assign every arc with cost $1$. Add two new vertices $s$ and $t$, and arcs from $s$ to every vertex of $X$ and arcs from every vertex of $Y$ to $t$. For a directed path $P$ from $s$ to $t$, its cost $c(P)=|E(P)|=|V(P)|-1$.

Apply the algorithm of Suurballe and Tarjan to find two internally disjoint directed $(s,t)$-paths $Q_1$ and $Q_2$ in $D$ such that $c(Q_1)+c(Q_2)=|V(Q_1)| + |V(Q_2)|-2$ is minimum. It follows from the minimality of $|V(Q_1)|+|V(Q_2)|$ that each $Q_i$ contains exactly one vertex of $X$ and exactly one vertex of $Y$.
Let $P_i = Q_i - \{s,t\}$ for $i\in\{1,2\}$. Then $P_1$ and $P_2$ are two disjoint paths joining a vertex of $X$ and a vertex of $Y$ and internally disjoint from $X \cup Y$. 

In the following, we show that $|V(P_1)|+|V(P_2)|$ is the smallest among all pairs of disjoint paths from $X$ to $Y$. Suppose to the contrary that $G$ has two disjoint paths $P_1'$ and $P_2'$ from $X$ to $Y$ such that 
\[ |V(P_1')| + |V(P_2')| < |V(P_1)| + |V(P_2)|.\]
Then adding the arc from $s$ to the end vertex of $P_1'$ in $X$ and the arc from the end vertex of $P_2'$ in $Y$ to $t$ forms two internally disjoint directed $(s,t)$-paths $Q_1'$ and $Q_2'$ in $D$. Then 
\begin{align*}
c(Q_1')+c(Q_2')&=|V(Q_1')|+|V(Q_2')|-2=  |V(P_1')| + |V(P_2')|\\
&<|V(P_1)|+|V(P_2)|=|V(Q_1)|+|V(Q_2)|-2=c(Q_1)+c(Q_2),
\end{align*}
which contradicts the minimality of $c(Q_1)+c(Q_2)$. Hence $|V(P_1)|+|V(P_2)|$ is minimum. It follows from Lemma~\ref{lem:joint-paths} that 
\[|V(P_i)|\le \frac{3n-6}{\delta(G)} \ \ \mbox{ for both } i\in \{1,2\}. \]

Note that $|E(D)|\le 2|E(G)|+n=2m+n$ and $|V(D)|=|V(G)|+2$. It follows from the result of Suurballe and Tarjan that the complexity to find the two paths is \[O\Big ((2m+n)\log_{1+(2m+n)/(n+2)} (n+2) \Big )=O(m\log_{2+2m/n} n) =O(m\log_{2m/n} n)\] since $m\ge n$. This completes the proof. 
\end{proof}

Now, we are going to analyze the complexity to construct a 2-connected subgraph of order $\ell$ for any $\ell \in \{4,\ldots, n\}$ and prove Corollary~\ref{cor:complexity}.  Assume that $G$ is an $n$-vertex graph with $m$ edges such that $\delta(G) \ge (1+\sqrt{7})\sqrt{n}$ and $n\ge 4$. 
If $\ell$ is between $4$ and $\lceil \sqrt{7n}\rceil$, it follows directly from Corollary~\ref{cor:small-order} that it takes $O(n^3)$ steps to construct a 2-connected subgraph of order $\ell$. Now assume $\ell$ is between $\lceil \sqrt{7n}\rceil+1$ and $n$. First use Corollary~\ref{cor:small-order} to construct 2-connected subgraphs $X$ and $Y$, which runs $O(n^3)$ time. Then find $Q$ and the set $\cup_{i\ge 2} A_i(v_0)$, which also runs $O(n^3)$ time. 
Then apply Proposition \ref{prop:algorithm} to find two joining paths $P_1$ and $P_2$, which takes $O(m\log_{2m/n}n)$ time. The final step to add vertices from $\cup_{i\ge 2}A_i(v_0)$ takes $O(n)$ time. Note that $O(m\log_{2m/n}n)\subseteq O(n^3)$. Therefore, it takes $O(n^3)$ time to construct a 2-connected subgraph of a given order $\ell\in \{4,\ldots, n\}$.

\bigskip
\bigskip
\noindent{\large\bf Declaration of AI Use}

\noindent The authors use ChatGPT to discover Lemma~\ref{lem:shortest-X-path}, which helps to improve the minimum degree bound and leads to a complete proof of Conjecture~\ref{conj}. 

\bigskip
\noindent{\large\bf Acknowledgment}

\noindent The authors declare that no funds, grants, or other support were received during the preparation of this manuscript.

\bigskip
\noindent{\large \bf Conflicts of Interest}

\noindent The authors declare no conflicts of interest.

\bigskip
\noindent{\large \bf Data Availability Statement}

\noindent Data sharing is not applicable to this article as no new data were created or analyzed in this study.

\end{document}